\documentclass[11pt,a4paper]{article}
\usepackage[hmargin=23mm,vmargin=21mm,headheight=15pt]{geometry}
\usepackage{amsmath,amssymb}

\usepackage[unicode,hidelinks]{hyperref}

\numberwithin{equation}{section}
\newtheorem{theorem}{Theorem}[section]
\newtheorem{lemma}[theorem]{Lemma}
\newtheorem{proposition}[theorem]{Proposition}
\newtheorem{remark}[theorem]{Remark}
\newenvironment{proof}[1][Proof]{\par\noindent\textbf{#1.}\quad}{\par}
\newcommand{\dd}{\mathrm d}
\newcommand{\ip}[2]{\langle #1,#2\rangle}
\hypersetup{pdftitle={Heil's Conjecture}}
\title{\bfseries Heil's Conjecture}
\author{Jinwei Pan and Hailin Jin}
\date{November 22, 2026}
\begin{document}
\maketitle
\vspace{-15pt}

\begin{abstract}
Let $K\subset\mathbb R^d$ be a strictly convex reduced body, where $d\ge2$, and let $\delta$ be its minimum width. Reducedness implies that the surface area measure of $K$ is concentrated on the set $A$ of minimum-width directions. For each direction in $A$, the support point of the difference body $K-K$ is the corresponding point of tangency with its inscribed ball. This identifies the surface area measure of the difference body on $A$. A measure inequality for Minkowski sums then gives absolute continuity of the surface area measure of $K$. In the main proof, Alexandrov second-order expansions yield a lower bound on the second derivatives of local convex graphs. This allows us to construct a global outer supporting ball of radius $\delta$ for each supporting unit normal and to conclude that $K$ has constant width.
\end{abstract}

\section{The problem and the main theorem}
Heil asked whether every strictly convex reduced body in Euclidean space has constant width. Dekster~\cite{deksterplane} answered this question affirmatively in dimension two in 1986. Groemer~\cite{groemer} proved that every smooth reduced body has constant width in any dimension, where smoothness means that each boundary point has a unique supporting hyperplane. Lassak and Martini~\cite{lm} list the strictly convex case for $d\ge3$ as Problem 1. We use surface area measures and the difference body to treat the case in which the boundary may have nonsmooth points.

The proof of the main theorem appears in Section 6. It uses the surface area measure estimates in Sections 2 and 3 to construct outer supporting balls of a fixed radius. Section 4 relates these estimates to Dekster's classical criterion.

Nikonorov~\cite{nikonorov} proposed a three-dimensional counterexample in Theorem 2.1. Martini, Montejano, and Oliveros~\cite{cwb} point out a flaw in the argument on p.~163. Section 5 examines the reducedness of Nikonorov's construction and discusses Lassak's large-diameter example.

A convex body is a compact convex set with nonempty interior. A convex body $K$ is strictly convex if its boundary contains no nondegenerate line segment. For a unit direction $u$, the width $w_K(u)$ is the distance between the two parallel supporting hyperplanes perpendicular to $u$. The minimum of these widths is the thickness, denoted by $\Delta(K)$. The body $K$ is reduced if $\Delta(C)<\Delta(K)$ for every proper convex subbody $C\subsetneq K$.

\begin{theorem}[Main theorem]\label{thm:main}
Let $d\ge2$. If a convex body $K\subset\mathbb R^d$ is strictly convex and reduced, then every unit direction $u$ satisfies
\begin{equation}\label{eq:main}
 w_K(u)=\Delta(K).
\end{equation}
\end{theorem}

\section{Minimum-width directions and surface area measure}
For a convex body $C$, its homogeneous support function and its support face in a unit direction $u$ are given by
\begin{equation}\label{eq:support}
 h_C(z)=\max_{x\in C}\ip{x}{z},\qquad
 F_C(u)=\{x\in C:\ip{x}{u}=h_C(u)\}.
\end{equation}
Thus $w_C(u)=h_C(u)+h_C(-u)$. If $C$ is strictly convex, then $F_C(u)$ is a singleton. A boundary point is called regular if it has a unique outer unit normal. A boundary point is called exposed if it is the sole point of some support face. Every boundary point of a strictly convex body is exposed.

Fix $K$ as in the main theorem, write $\delta=\Delta(K)>0$, and let
\begin{equation}\label{eq:minimal}
 A=\{u\in S^{d-1}:w_K(u)=\delta\}.
\end{equation}
The width function is continuous, so $A$ is nonempty and closed. The following lemma gives a self-contained proof for exposed points. Lassak~\cite{lassak} states at the start of Section 2 on p.~366 that the section concerns reduced bodies in $E^d$. The theorem there applies to every extreme point. See also Theorem 1 on p.~208 of the survey~\cite{lm}.

\begin{lemma}[Minimum-width supporting slabs at exposed points]\label{lem:exposed}
Suppose $K$ is reduced. Every exposed point of $K$ lies on the boundary of a minimum-width supporting slab. Equivalently, for each exposed point there is some $u\in A$ for which the point belongs to $F_K(u)$.
\end{lemma}
\begin{proof}
Let $p$ be an exposed point and choose a unit direction $e$ such that $F_K(e)=\{p\}$. Translate so that $0$ is an interior point of $K$ and set $a=h_K(e)>0$. For $0<\varepsilon<a$, define
\[
 K_\varepsilon=K\cap\{x:\ip{x}{e}\le a-\varepsilon\}.
\]
The inclusions $(1-\varepsilon/a)K\subset K_\varepsilon\subsetneq K$ show that each truncated body has nonempty interior and that $K_\varepsilon$ converges to $K$ in the Hausdorff metric as $\varepsilon\downarrow0$. The removed caps shrink to $p$. Otherwise, one could choose points in the caps that remain a positive distance from $p$ and pass to a convergent subsequence. Its limit would satisfy $\ip{x}{e}=a$, contradicting $F_K(e)=\{p\}$.

For each $\varepsilon$, choose a unit direction $u_\varepsilon$ attaining $\Delta(K_\varepsilon)$. Reducedness gives
\[
 w_{K_\varepsilon}(u_\varepsilon)=\Delta(K_\varepsilon)
 <\delta\le w_K(u_\varepsilon).
\]
Since $K_\varepsilon\subset K$, truncation cannot increase either of the support values in directions $u_\varepsilon$ and $-u_\varepsilon$. Their sum strictly decreases, so at least one of the values strictly decreases. Width is invariant under reversing the direction, so we can choose the sign of $u_\varepsilon$ to ensure that $h_{K_\varepsilon}(u_\varepsilon)<h_K(u_\varepsilon)$. If $x\in F_K(u_\varepsilon)\cap K_\varepsilon$, then $h_{K_\varepsilon}(u_\varepsilon)\ge\ip{x}{u_\varepsilon}=h_K(u_\varepsilon)$, a contradiction. Thus the entire support face $F_K(u_\varepsilon)$ lies in the removed cap $K\setminus K_\varepsilon$.

Choose any $x_\varepsilon\in F_K(u_\varepsilon)$. Since the caps shrink to $p$, we have $x_\varepsilon\to p$. Along a sequence $\varepsilon\downarrow0$, take a subsequence such that $u_\varepsilon\to u$. For every $y\in K$, passing to the limit in $\ip{y}{u_\varepsilon}\le\ip{x_\varepsilon}{u_\varepsilon}$ gives $p\in F_K(u)$.

Hausdorff convergence gives uniform convergence of the support functions on the sphere and hence uniform convergence of the width functions. In particular, $\Delta(K_\varepsilon)\to\Delta(K)$. Taking the limit of $w_{K_\varepsilon}(u_\varepsilon)=\Delta(K_\varepsilon)$ gives $w_K(u)=\delta$, so $u\in A$.
\end{proof}

Let $\sigma$ denote the unnormalized $(d-1)$-dimensional Hausdorff measure on $S^{d-1}$. For any convex body $C$, let $\Gamma_C$ be the set of pairs $(x,u)\in\partial C\times S^{d-1}$ satisfying $x\in F_C(u)$. Continuity of the support function implies that $\Gamma_C$ is compact. For every positive integer $m$, the set of boundary points with two outer unit normals at distance at least $1/m$ is compact. Indeed, it is the projection onto the first coordinate of the compact set
\[
 \{(x,u,v):(x,u),(x,v)\in\Gamma_C,\ |u-v|\ge1/m\}.
\]
The nonregular points form the countable union of these compact sets, so the set $\partial_{\mathrm{reg}} C$ of regular points is Borel. The unique outer unit normal map $\nu_C$ is continuous on this set in its relative topology. Indeed, if regular points $x_j$ converge to a regular point $x$, the closedness of $\Gamma_C$ implies that $\nu_C(x)$ is the only possible accumulation point of $\nu_C(x_j)$. Compactness of the sphere then gives $\nu_C(x_j)\to\nu_C(x)$.

The boundary of a convex body is regular almost everywhere, as follows from local Lipschitz representations by convex graphs and Rademacher's theorem. Define the surface area measure by $S_C=(\nu_C)_*(\mathcal H^{d-1}|_{\partial_{\mathrm{reg}} C})$. For each Borel set $E$ on the sphere, $S_C(E)$ is the $(d-1)$-dimensional Hausdorff measure of $\{x\in\partial_{\mathrm{reg}} C:\nu_C(x)\in E\}$. See~\cite{hugs} for the weak continuity of the surface area measure.

\begin{lemma}[Concentration on the minimum-width directions]\label{lem:concentration}
If $K$ is strictly convex and reduced, then $S_K(S^{d-1}\setminus A)=0$.
\end{lemma}
\begin{proof}
Strict convexity makes every boundary point an exposed point. At a regular point $p$, the minimum-width direction given by Lemma~\ref{lem:exposed} must be the unique outer unit normal at $p$. The assertion follows from the definition of the surface area measure.
\end{proof}

\section{Surface area measure of the difference body on the set of minimum-width directions}
Let $B^d$ be the closed unit ball and set $L=K-K$. The support functions and support faces of a Minkowski sum satisfy
\begin{equation}\label{eq:sum}
 h_{P+Q}(u)=h_P(u)+h_Q(u),\qquad
 F_{P+Q}(u)=F_P(u)+F_Q(u).
\end{equation}
The second identity follows because $\ip{p+q}{u}$ attains its maximum exactly when each summand attains its own maximum.

\begin{lemma}[Contact points of the difference body in minimum-width directions]\label{lem:contact}
The difference body $L$ is strictly convex. For every Borel set $E\subset A$,
\begin{equation}\label{eq:exact}
 S_L(E)=\delta^{d-1}\sigma(E).
\end{equation}
\end{lemma}
\begin{proof}
By~\eqref{eq:sum}, each support face of $L$ is the sum of two singletons. Thus $L$ is strictly convex. Also, $h_L(u)=w_K(u)\ge\delta$, so $\delta B^d\subset L$. For $u\in A$, the point $\delta u\in L$ satisfies $\ip{\delta u}{u}=h_L(u)$, hence $F_L(u)=\{\delta u\}$. If $v$ is also an outer unit normal at $\delta u$, then $\delta\le h_L(v)=\delta\ip{u}{v}\le\delta$, which implies $v=u$. Thus $\delta u$ is a regular boundary point of $L$ whose unique outer unit normal is $u$.

It follows that the regular boundary points of $L$ whose outer unit normals belong to $E$ form exactly the dilated set $\delta E=\{\delta u:u\in E\}$. Applying the scaling law for Hausdorff measure to this set gives~\eqref{eq:exact}.
\end{proof}

\begin{lemma}[Surface area measure of a Minkowski summand]\label{lem:measure-monotone}
For convex bodies $P,Q\subset\mathbb R^d$, we have $S_P\le S_{P+Q}$ as Borel measures.
\end{lemma}
\begin{proof}
First suppose $P$ and $Q$ are full-dimensional convex polytopes. Their surface area measures are concentrated on the outer unit normals to their facets, and each atom has mass equal to the area of its facet. If $u$ is the normal of a facet of $P$, then~\eqref{eq:sum} shows that $F_{P+Q}(u)$ contains a translate of $F_P(u)$. Thus $F_{P+Q}(u)$ is also a facet and its area is at least that of $F_P(u)$. This proves $S_P\le S_{P+Q}$ for polytopes.

Choose finite $1/j$-nets in $P$ and $Q$ and add $d+1$ affinely independent interior points to each net. Their convex hulls are full-dimensional polytopes $P_j$ and $Q_j$ at Hausdorff distance at most $1/j$ from $P$ and $Q$, respectively. The Hausdorff distance is subadditive under Minkowski addition, so $P_j+Q_j\to P+Q$. By Theorem~1.1 and Eq.~(1.2) of Hug and Schneider~\cite{hugs}, Hausdorff convergence of convex bodies implies weak convergence of their surface area measures. Hence, for every nonnegative continuous function $f$ on the sphere,
\[
 \int f\,\dd S_P
 =\lim_j\int f\,\dd S_{P_j}
 \le\lim_j\int f\,\dd S_{P_j+Q_j}
 =\int f\,\dd S_{P+Q}.
\]
For any nonempty proper open set $U\subset S^{d-1}$, the continuous functions
\[
 f_j(u)=\min\{1,j\,\operatorname{dist}(u,S^{d-1}\setminus U)\}
\]
increase pointwise to the indicator of $U$. The monotone convergence theorem gives $S_P(U)\le S_{P+Q}(U)$. For the empty set and the entire sphere, use the constant functions $0$ and $1$, respectively. For any Borel set $E$ and any open set $U$ containing it, we have $S_P(E)\le S_P(U)\le S_{P+Q}(U)$. Taking the infimum over such $U$ and using the outer regularity of $S_{P+Q}$ gives $S_P(E)\le S_{P+Q}(E)$.
\end{proof}

\begin{proposition}[Absolute continuity of the surface area measure]\label{prop:ac}
If $K$ is strictly convex and reduced, then for every Borel set $F$ on the sphere,
\begin{equation}\label{eq:estimate}
 S_K(F)\le \delta^{d-1}\sigma(F\cap A).
\end{equation}
In particular, $S_K$ is absolutely continuous with respect to $\sigma$.
\end{proposition}
\begin{proof}
Lemma~\ref{lem:concentration} gives $S_K(F)=S_K(F\cap A)$. Taking $P=K$ and $Q=-K$ in Lemma~\ref{lem:measure-monotone} gives $S_K(F\cap A)\le S_L(F\cap A)$. Evaluating the right-hand side by Lemma~\ref{lem:contact} yields~\eqref{eq:estimate}.
\end{proof}

\section{Connection with Dekster's outer supporting ball criterion}
Following the definition preceding Theorem 2 on p.~209 of Lassak and Martini~\cite{lm}, a closed ball $B$ is an outer supporting ball for $C$ at $p\in\partial C$ if $B$ is tangent at $p$ to a support hyperplane of $C$ and $C\cap U\subset B$ for some neighborhood $U$ of $p$. The following lemma gives a tangent ball that contains the entire convex body. This conclusion appears in Hug~\cite[Theorem 3.7, p.~455]{hugcurvature}. We give a direct construction.

\begin{lemma}[Absolute continuity and outer supporting balls]\label{lem:outer-ball}
Let $C\subset\mathbb R^d$ be a convex body with $S_C\ll\sigma$. Then for $\mathcal H^{d-1}$-almost every $p\in\partial C$, there is a closed ball containing $C$ and tangent to it at $p$.
\end{lemma}
\begin{proof}
The homogeneous support function $h_C$ is finite and convex on $\mathbb R^d$. By Alexandrov's theorem on second-order differentiability~\cite[Theorem 1.1]{azagra}, it admits a second-order Taylor expansion at Lebesgue-almost every nonzero point. The existence of such an expansion is invariant under scaling along a positive ray, since $h_C(tu+z)=t h_C(u+z/t)$ for $t>0$. Integrating over the annulus $1<|z|<2$ in polar coordinates shows that the expansion also exists at $\sigma$-almost every direction $u$ on the sphere.

Fix such a direction $u$ and let $p=\nabla h_C(u)$. Differentiability implies that $p$ is the unique support point in direction $u$ and that $h_C(u)=\ip p u$. As unit vectors $v$ tend to $u$, the second-order expansion gives
\[
 h_C(v)-\ip p v=O(|v-u|^2).
\]
The supremum below is finite. Near $u$, this follows from the expansion and the identity $1-\ip u v=|v-u|^2/2$. Away from $u$, it follows from compactness of the sphere and a positive lower bound on the denominator. Choose a positive number
\[
 R>\sup_{v\in S^{d-1},\,v\ne u}
 \frac{h_C(v)-\ip p v}{1-\ip u v}.
\]
Every unit vector $v$ then satisfies
\begin{equation}\label{eq:ball-support}
 h_C(v)\le \ip p v+R(1-\ip u v)
 =h_{B(p-Ru,R)}(v),
\end{equation}
where $B(p-Ru,R)$ denotes the closed ball with center $p-Ru$ and radius $R$. By the inclusion criterion for support functions, the ball contains $C$. At $p$ it is tangent to the support hyperplane with outward unit normal $u$.

Let $N$ be a Borel set of $\sigma$-measure zero containing all directions where the second-order expansion fails to exist. Since $S_C\ll\sigma$, we have $S_C(N)=0$. Thus the set of regular boundary points whose outward normals lie in $N$ has zero surface area. The set of nonregular boundary points also has zero surface area. The construction applies at every remaining boundary point.
\end{proof}

\paragraph{Relation to the classical criterion}
Lassak and Martini~\cite[Theorem 2, p.~209]{lm} and Martini, Montejano, and Oliveros~\cite[Theorem 7.4.6]{cwb} both state Dekster's criterion in the following form. A reduced Euclidean convex body is of constant width if it has an outer supporting ball in the above sense at almost every boundary point. The abstract of Dekster's journal article~\cite{dekstersphere} and the abstract of his Oberwolfach report from the same year~\cite[p.~6]{deksteroberwolfach} both state that the radius may depend on the point of contact.

Proposition~\ref{prop:ac} and Lemma~\ref{lem:outer-ball} give a tangent ball containing all of $K$ at almost every boundary point. These balls satisfy the local inclusion condition in the survey. Under the formulation of Dekster's criterion cited above, this supplies another route to~\eqref{eq:main}. Section~6 gives an independent proof of the main theorem by directly constructing containing balls of radius $\delta$.

\begin{remark}[The role of strict convexity]\label{rem:strict}
In Sections~2--4, strict convexity ensures that every boundary point is exposed and that the difference body has a unique support point in every direction. The first fact is used in Lemma~\ref{lem:concentration}. The second gives the exact correspondence of contact points in~\eqref{eq:exact}. Section~6 also uses strict convexity to put the midpoints of minimum-width chords in the interior and to place the support points of nearby directions in a local convex graph by uniqueness of the support point. A boundary point may have more than one support hyperplane. The local graph construction in Section~6 applies to every outward unit normal at such a point.
\end{remark}

\section{Examination of Nikonorov's three-dimensional construction}
Let $a=1/(2\sqrt{2})$. The vertices of the regular tetrahedron are $A_1=a(1,1,1)$, $A_2=a(1,-1,-1)$, $A_3=a(-1,1,-1)$, and $A_4=a(-1,-1,1)$. The body in Theorem 2.1 on pp.~109--110 of~\cite{nikonorov} is $K_0=\bigcap_{i=1}^4 B(A_i,1)$. Indeed, if $x=\sum_{j\ne i} t_j A_j$ with all $t_j\ge0$, then $\ip{x}{A_j-A_i}=4a^2t_j\ge0$ for every $j\ne i$, so $A_i$ is a farthest center from $x$. The four cones of this form cover $\mathbb R^3$, and the portions of the boundary in these cones are precisely the four spherical patches in Nikonorov's construction.

Let $e=A_1/|A_1|$. The spheres centered at $A_j$, $j=2,3,4$, have outward normals $A_1-A_j$ at $A_1$. Their sum is $4A_1$, so $e$ is an outward normal to $K_0$ at $A_1$ and $h_{K_0}(e)=\ip{A_1}{e}=|A_1|$. For every $x\in K_0\subset B(A_1,1)$, we have $\ip{x}{e}=\ip{A_1}{e}+\ip{x-A_1}{e}\ge |A_1|-1$. Thus $h_{K_0}(-e)\le1-|A_1|$. Adding gives $w_{K_0}(e)\le1$ and hence $\Delta(K_0)\le1$.

Set $r=\sqrt{3}/2$ and $p_0=(a-r,0,0)$. The point $p_0$ lies on the first two spheres and in the interior of the other two balls. The first ball gives an outward unit normal to $K_0$ at $p_0$, namely $u_0=p_0-A_1=(-r,-a,-a)$. Put $z=(5,-6,-6)$. For $j=2,3,4$ we have $\ip{A_1-A_j}{z}<0$, so for sufficiently small $t>0$ the point $q=A_1+tz$ lies in the interior of all four balls. Since $\ip{u_0}{z}=3\sqrt{2}-5\sqrt{3}/2<0$, it follows that
\[
 w_{K_0}(u_0)\ge\ip{p_0-q}{u_0}=1-t\ip{z}{u_0}>1.
\]
Because $\ip{p_0-A_1}{u_0}=1$ and $\ip{q-A_1}{u_0}<0$, the plane through $A_1$ perpendicular to $u_0$ has points of $K_0$ on both sides.

The outward unit normal to the second sphere at $p_0$ is $u_2=p_0-A_2=(-r,a,a)$. Its inner product with $u_0$ is $1/2$, so the two spheres meet transversely at $p_0$. Take the tangent vector $b=\ip{u_2}{u_0}u_0-u_2$ to the first sphere at $p_0$ and consider the curve on that sphere given by
\[
 p(t)=A_1+\frac{u_0+tb}{|u_0+tb|}.
\]
Since $p(0)=p_0$ and $p'(0)=b$, the derivative of $|p(t)-A_2|^2$ at $t=0$ is $2\ip{u_2}{b}=-3/2$. Thus $p(t)$ lies in the interior of the second ball for sufficiently small $t>0$. The inequalities for the third and fourth balls are already strict at $p_0$ and remain strict at $p(t)$ by continuity. Therefore $p(t)\in\partial K_0$ is a regular point, with unique outward unit normal $p(t)-A_1$ tending to $u_0$. The continuity of the width function gives widths strictly greater than $1$ in these normal directions for all sufficiently small positive $t$.

Since $|A_i|=\sqrt{3/8}<1$, the origin is interior to $K_0$. The open segment joining any two distinct points of $K_0$ lies in the interior of each of the defining balls. There are finitely many balls, so the segment lies in the interior of $K_0$. Thus $K_0$ is strictly convex. If $K_0$ were reduced, Lemma~\ref{lem:exposed} would require the unique outward normal at each of the regular points above to be a minimum-width direction. Yet these directions have widths greater than $1\ge\Delta(K_0)$. Hence $K_0$ fails to be reduced. This identifies the point at which the reducedness argument on p.~110 of the original article breaks down.

Each boundary point of $K_0$ lies on at least one of the defining spheres, and the corresponding ball contains all of $K_0$ and is an outer supporting ball there. By Dekster's criterion in the form stated in Section~4, if $K_0$ were reduced, then it would have constant width, contrary to the different widths in the two directions above.

\subsection*{Lassak's example with large diameter}
Lassak's three-dimensional construction in Fig.~2 on p.~558 of~\cite{lassakdiam} yields a reduced body $Z$ of thickness $1$ and diameter $\sqrt{g^2+1}$, where $g\ge1$. The survey~\cite{lm} reproduces the construction in Fig.~5 on p.~208 and describes it on p.~211. Place the base disk $D$ in the plane $z=0$ and the body of revolution $J$ in $z\ge0$. Its height is $\sqrt{3}/2$, and the reflected body $J'$ lies in $z\ge g-\sqrt{3}/2>0$. Hence $z=0$ supports $Z$. The support face is the convex hull of the two circular arcs in the original construction and contains the chord $[p,q]$. Thus the boundary of $Z$ contains a nondegenerate segment. This support face also has infinitely many extreme points, so $Z$ is not a polytope. The higher-dimensional extension on pp.~558--559 of~\cite{lassakdiam} replaces the circular arcs with spherical patches. Its support face likewise contains a nondegenerate chord.

\section{A direct proof of constant width from a curvature lower bound}
We prove Theorem~\ref{thm:main}, retaining the notation $A$ for the set of minimum-width directions in \eqref{eq:minimal} and $\delta=\Delta(K)$. We convert the measure estimate in Proposition~\ref{prop:ac} into a second-order lower bound for local convex graphs that yields global outer supporting balls of fixed radius $\delta$. All second-order expansions below are pointwise Alexandrov expansions, that is, second-order polynomials with a remainder of order $o(|\xi|^2)$.

\begin{lemma}[Normal cone generators and convex graphs in supporting directions]\label{lem:active-normal}
For $p\in\partial K$, let $A_p=\{u\in A:\ip{p}{u}=h_K(u)\}$ and let $N_K(p)=\{v:\ip{x-p}{v}\le0\ \forall x\in K\}$ be the outer normal cone. Then
\begin{equation}\label{eq:active-normal}
 K=\bigcap_{u\in A}\{x:\ip{x}{u}\le h_K(u)\},\qquad
 N_K(p)=\operatorname{cone}(A_p).
\end{equation}
Here $\operatorname{cone}$ denotes the set of all finite nonnegative linear combinations. For any $v\in N_K(p)\cap S^{d-1}$, there is an open ball $D$ about the origin in $v^\perp$ on which the boundary near $p$ can be represented as $p+s-f(s)v$. The function $f$ is finite, convex, and locally Lipschitz, with $f\ge0$ and $f(0)=0$.
\end{lemma}
\begin{proof}
Choose $o\in\operatorname{int}K$ and $r>0$ such that $B(o,r)\subset K$. By strict convexity and Lemma~\ref{lem:exposed}, every boundary point has an outer normal in a minimum-width direction, so $A_p$ is nonempty. If $y\notin K$, the segment from $o$ to $y$ first meets the boundary at $p=o+\lambda(y-o)$ for some $0<\lambda<1$. For $u\in A_p$ we have $\ip{p-o}{u}=h_K(u)-\ip{o}{u}\ge r$, and hence
\[
 \ip{y-p}{u}=(\lambda^{-1}-1)\ip{p-o}{u}>0.
\]
Thus $y$ violates the supporting inequality in direction $u$, proving the first identity in \eqref{eq:active-normal}.

Let $C=\operatorname{cone}(A_p)$. The set $A_p$ is closed in the sphere and thus compact. Its convex hull is also compact by finite dimensionality. Every element of $C$ has the form $\alpha c$ with $\alpha\ge0$ and $c\in\operatorname{conv}(A_p)$. Since $\ip{p-o}{c}\ge r$, if a sequence $\alpha_jc_j$ converges, then $\alpha_j$ is bounded. Passing to a subsequence along which both $\alpha_j$ and $c_j$ converge shows that the limit still lies in $C$. Therefore $C$ is a closed convex cone. Every $u\in A_p$ is an outer normal, so $C\subset N_K(p)$.

If there were a $v\in N_K(p)\setminus C$, separation from the closed convex cone would give a vector $b$ with $\ip{b}{v}>0$ and $\ip{b}{u}\le0$ for every $u\in A_p$. Replacing $b$ by $b+\varepsilon(o-p)$ for sufficiently small $\varepsilon>0$ preserves $\ip{b}{v}>0$ and gives $\ip{b}{u}\le-\varepsilon r$ for every $u\in A_p$. Set $E_b=\{u\in A:\ip{b}{u}\ge0\}$. This is a closed subset of the compact set $A$ and is disjoint from $A_p$. If $E_b$ is nonempty, the continuous function $h_K(u)-\ip{p}{u}$ has a strictly positive minimum $m$ on $E_b$. Choose $t>0$ with $t|b|<m$. Then $p+tb$ satisfies all supporting inequalities with directions in $E_b$. For directions in $A\setminus E_b$, moving along $b$ decreases the inner product. If $E_b$ is empty, this last argument suffices. Hence $p+tb\in K$, contradicting $\ip{p+tb-p}{v}>0$. This proves the second identity in \eqref{eq:active-normal}.

To construct the local graph, first choose $q_u\in F_K(-u)$ for each $u\in A_p$. By \eqref{eq:sum} and the proof of Lemma~\ref{lem:contact},
\begin{equation}\label{eq:width-chord}
 p-q_u\in F_{K-K}(u)=\{\delta u\},\qquad q_u=p-\delta u\in F_K(-u).
\end{equation}
Since $\delta>0$ and $K$ is strictly convex, the midpoint $p-\delta u/2$ of this chord lies in $\operatorname{int}K$. Write the outer unit normal $v$ as $\sum_j\alpha_j u_j$ with $u_j\in A_p$ and $\alpha_j\ge0$, and let $\alpha=\sum_j\alpha_j>0$. The convex combination of the corresponding chord midpoints with weights $\alpha_j/\alpha$ gives $p-tv\in\operatorname{int}K$, where $t=\delta/(2\alpha)>0$.

For all sufficiently small $s\in v^\perp$, the point $p+s-tv$ remains in $\operatorname{int}K$. Define $\ell(s)=\max\{a:p+s+av\in K\}$. The line sections are nonempty and $K$ is compact, so the maximum exists. Taking convex combinations of the upper endpoints of two such sections shows that $\ell$ is concave. It is finite on an open ball and hence locally Lipschitz. The supporting inequality gives $\ell\le0$ and $\ell(0)=0$. Shrink the open ball $D$ so that $\ell(s)>-t/2$ for $s\in D$. In the cylindrical neighborhood given by $s\in D$ and $|a|<t/2$, if $a<\ell(s)$, the point $p+s+av$ lies on the open segment between the interior point $p+s-tv$ and the upper endpoint. It therefore belongs to $\operatorname{int}K$. If $a>\ell(s)$, the point is outside $K$. Thus the boundary is exactly the graph of the upper endpoints, as required with $f=-\ell$. This construction applies to every unit vector in $N_K(p)$.
\end{proof}

\begin{lemma}[Support-function Hessian bound at density points]\label{lem:density-hessian}
For $\mathcal H^{d-1}$-almost every $x\in\partial K$, the unique outer unit normal $u$ is a spherical density point of $A$, and $h_K$ has a second-order expansion at $u$ whose Hessian satisfies
\begin{equation}\label{eq:hessian-upper}
 0\le D^2h_K(u)|_{u^\perp}\le\delta I.
\end{equation}
\end{lemma}
\begin{proof}
The homogeneous support functions $h_K$ and $h_{-K}$ are finite convex functions and thus admit second-order expansions almost everywhere in Euclidean space. Positive homogeneity gives $h(tu+z)=t h(u+z/t)$ for $t>0$, so a second-order expansion exists at $tu$ if and only if one exists at $u$. Choose a Borel set of Lebesgue measure zero containing the exceptional points for either function in the annulus $1<|z|<2$. Polar integration shows that for $\sigma$-almost every $u$, the radii of exceptional points along the ray in direction $u$ form a null set. Choosing a radius $t$ outside this exceptional set yields expansions for both functions at $tu$ and hence at $u$.

Let $A^{(1)}$ be the set of points where $A$ has spherical density $1$. The density theorem gives $\sigma(A\setminus A^{(1)})=0$. Choose a spherical Borel null set $N$ containing $A\setminus A^{(1)}$ and the directions at which either support function lacks a second-order expansion. Set $E_0=(S^{d-1}\setminus A)\cup N$. Lemma~\ref{lem:concentration} and Proposition~\ref{prop:ac} give $S_K(E_0)=0$. Write $\partial_{\mathrm{reg}}K$ for the set of regular boundary points and $\nu_K$ for the map assigning their unique outer unit normals. By the definition of surface area measure,
\[
 \mathcal H^{d-1}\bigl(\{x\in\partial_{\mathrm{reg}}K:\nu_K(x)\in E_0\}\bigr)=S_K(E_0)=0.
\]
The nonregular boundary points also have zero surface area. Thus at $\mathcal H^{d-1}$-almost every boundary point the normal lies in $A\setminus N$ and has both required properties.

Fix such a $u$ and use the local coordinates $\Phi(\xi)=(u+\xi)/\sqrt{1+|\xi|^2}$ for $\xi\in u^\perp$. The image of $|\xi|<r$ is exactly the open spherical ball of geodesic radius $\arctan r$ centered at $u$. The area Jacobian of $\Phi$ equals $1$ at the origin, so it has fixed bounds $m>0$ and $M<\infty$ from below and above on the tangent-space ball $D_r$ for all sufficiently small $r$. Write $E=\Phi^{-1}(A)$. The area change-of-variables formula gives $m|D_r\setminus E|\le \sigma(\Phi(D_r)\setminus A)$ and $\sigma(\Phi(D_r))\le M|D_r|$. Hence
\[
 \frac{|D_r\setminus E|}{|D_r|}
 \le \frac{M}{m}\frac{\sigma(\Phi(D_r)\setminus A)}{\sigma(\Phi(D_r))}\longrightarrow0.
\]
Thus $E$ has Lebesgue density $1$ at $\xi=0$.

Consider $G(\xi)=h_{K-K}(u+\xi)-\delta|u+\xi|$. Since $h_{K-K}=h_K+h_{-K}$ and the width is at least $\delta$, we have $G\ge0$, with zero set locally equal to $E$. The function $G$ has a second-order expansion at $\xi=0$. Because this is a minimum, the linear term vanishes and the Hessian $Q$ is positive semidefinite. Both conclusions follow by restricting the expansion to lines through the origin and considering both signs of the line parameter. If $Q\ne0$, there is an open set $\Omega$ of unit directions and a constant $c>0$ such that $\ip{Q\omega}{\omega}\ge c$ for every $\omega\in\Omega$. By the definition of the remainder $o(|\xi|^2)$, every sufficiently small nonzero $\xi$ with $\xi/|\xi|\in\Omega$ satisfies
\[
 G(\xi)\ge \tfrac12 c|\xi|^2-\tfrac14 c|\xi|^2>0.
\]
These points occupy a fixed positive proportion of each sufficiently small $D_r$, contradicting the density $1$ of the zero set $E$. If the tangent space is one-dimensional, one can use a half-interval, which occupies a proportion of $1/2$. Therefore $Q=0$.

As a function on the tangent space, $\delta|u+\xi|$ has Hessian $\delta I$ at the origin. Since $Q=0$, the Hessians of $h_K$ and $h_{-K}$ at $u$, restricted to $u^\perp$, sum to $\delta I$. Both are positive semidefinite by convexity, which gives \eqref{eq:hessian-upper}.
\end{proof}

\begin{lemma}[Local outer supporting balls and Hessian lower bounds]\label{lem:graph-hessian}
For every boundary point $x$ and normal $u$ as in Lemma~\ref{lem:density-hessian} and every $R>\delta$, the ball $B(x-Ru,R)$ contains the part of $K$ in some neighborhood of $x$. For every convex graph supplied by Lemma~\ref{lem:active-normal}, the following holds for Lebesgue-almost every $s\in D$:
\begin{equation}\label{eq:hessian-lower}
 D^2 f(s)\ge I/\delta.
\end{equation}
\end{lemma}
\begin{proof}
First construct a local ball at a point $x$ as in Lemma~\ref{lem:density-hessian}. Since $x= \nabla h_K(u)$ and $h_K(u)=\ip{x}{u}$, the second-order expansion and \eqref{eq:hessian-upper} give
\[
 h_K(u+\xi)-\ip{x}{u+\xi}\le \tfrac{\delta}{2}|\xi|^2+o(|\xi|^2),
 \qquad \xi\in u^\perp.
\]
Fix $R>\delta$. Since $R(\sqrt{1+|\xi|^2}-1)=(R/2)|\xi|^2+o(|\xi|^2)$, the left-hand side above is at most $R(\sqrt{1+|\xi|^2}-1)$ for all sufficiently small $\xi$. Adding back $\ip{x}{u+\xi}$ gives the support value of the ball $B(x-Ru,R)$ at $u+\xi$ on the right-hand side. Positive homogeneity extends the comparison to all unit directions near $u$.

If local containment failed, there would exist $y_j\in K\setminus B(x-Ru,R)$ with $y_j\to x$. Set $w_j=(y_j-x+Ru)/|y_j-x+Ru|$. Then $w_j\to u$ and
\[
 \ip{y_j}{w_j}=\ip{x-Ru}{w_j}+|y_j-x+Ru|
 > h_{B(x-Ru,R)}(w_j).
\]
This contradicts the support function comparison for directions near $u$, proving local containment.

Now fix any convex graph $X(s)=p+s-f(s)v$, where $s\in D\subset v^\perp$. Let $Z$ be the exceptional boundary set of Lemma~\ref{lem:density-hessian}, so $\mathcal H^{d-1}(Z)=0$. Intersect $Z$ with the graph and apply the translated orthogonal projection $y\mapsto P_{v^\perp}(y-p)$. This map is $1$-Lipschitz and sends $X(s)$ to $s$. Consequently, the exceptional parameter set $\{s\in D:X(s)\in Z\}$ has zero $\mathcal H^{d-1}$ measure and hence zero Lebesgue measure in $v^\perp$. Also remove the null set where $f$ has no second-order expansion. For any remaining $s_0$, set $x=X(s_0)$ and $g=\nabla f(s_0)$.

For $e\in v^\perp$, the corresponding tangent vector to the graph is $e-\ip{g}{e}v$. The vector $g+v$ is orthogonal to each such tangent vector. The description of the cylindrical neighborhood in Lemma~\ref{lem:active-normal} gives $x-\varepsilon v\in\operatorname{int}K$ for all sufficiently small $\varepsilon>0$. The outer unit normal therefore has positive inner product with $v$, so $u=(g+v)/\sqrt{1+|g|^2}$. Set $y=X(s)$, $\tau=s-s_0$, and $\eta=f(s)-f(s_0)$. Since $y-x=\tau-\eta v$,
\[
 |y-x|^2=|\tau|^2+\eta^2,\qquad
 \ip{u}{y-x}=\frac{\ip{g}{\tau}-\eta}{\sqrt{1+|g|^2}}.
\]
Fix $R>\delta$. As proved above, there exists $\rho>0$ such that $K\cap B(x,\rho)\subset B(x-Ru,R)$. Let $L$ be a Lipschitz constant for $f$ on a neighborhood of $s_0$. If $s$ lies in this neighborhood and $|s-s_0|<\rho/\sqrt{1+L^2}$, then $|X(s)-x|\le\sqrt{1+L^2}|s-s_0|<\rho$. Since $y=X(s)\in K$, we have $|y-x+Ru|^2\le R^2$. Expanding and canceling $R^2$ gives $|y-x|^2+2R\ip{u}{y-x}\le0$. Substitution of the two identities above gives
\begin{equation}\label{eq:graph-bound}
 \eta-\ip{g}{\tau}\ge \frac{\sqrt{1+|g|^2}}{2R}(|\tau|^2+\eta^2).
\end{equation}
For any $e\in v^\perp$, set $\tau=te$. Write the second-order expansion of $f$ at $s_0$ as
\[
 \eta=t\ip{g}{e}+\tfrac12t^2\ip{D^2 f(s_0)e}{e}+o(t^2).
\]
Divide both sides of \eqref{eq:graph-bound} by $t^2/2$. The expansion shows that the left-hand side tends to $\ip{D^2 f(s_0)e}{e}$. Taking the limit on the right-hand side using $\eta/t\to\ip{g}{e}$ gives
\[
 \ip{D^2 f(s_0)e}{e}\ge
 \frac{\sqrt{1+|g|^2}}{R}\bigl(|e|^2+\ip{g}{e}^2\bigr)
 \ge |e|^2/R.
\]
For each fixed $R>\delta$, we first take $t\to0$, allowing the neighborhood radius $\rho$ to depend on $R$. The full-measure set from which $s_0$ is chosen is independent of $R$, so we may then let $R\downarrow\delta$ to obtain \eqref{eq:hessian-lower}.
\end{proof}

\begin{lemma}[Convexity from a Hessian lower bound]\label{lem:strong-graph}
Let $f$ be a finite convex function on an open ball $D$. If $D^2 f\ge c I$ almost everywhere in the Alexandrov sense, where $c\ge0$, then $f(s)-c|s|^2/2$ is convex on $D$.
\end{lemma}
\begin{proof}
First consider the one-dimensional case. Let $\varphi$ be convex on an open interval and suppose that the second derivative in its second-order expansion is at least $c$ almost everywhere. By convexity, the right derivative $r=\varphi'_+$ is locally bounded and nondecreasing. The function $\varphi$ is locally Lipschitz, so on each compact subinterval it is an integral of $r$ plus a constant. The distributional derivative $Dr$ is a nonnegative measure with decomposition $Dr=r'(t)\,\dd t+\mu_s$, where $r'$ is the ordinary derivative of the monotone function $r$ and $\mu_s$ is a nonnegative singular measure.

At any point $t$ where $r$ is differentiable, integrating $r(t+h)=r(t)+r'(t)h+o(|h|)$ gives
\[
 \varphi(t+h)=\varphi(t)+r(t)h+\tfrac12 r'(t)h^2+o(h^2).
\]
On the full-measure set where both expansions exist, $r'(t)$ equals the second derivative in the assumed expansion, so $r'\ge c$ almost everywhere. Thus $Dr-c\,\dd t$ is nonnegative. Because $r$ is right-continuous, it follows that $r(t)-ct$ is nondecreasing. Integration now yields the convexity of $\varphi(t)-ct^2/2$.

In higher dimensions, fix a unit vector $e$ and write points of $D$ as $z+te$ with $z\perp e$. By Fubini's theorem, for almost every $z$ with a nonempty slice interval, $f$ has a second-order expansion at $z+te$ with second derivative in direction $e$ at least $c$ for almost every $t$ in that interval. The one-dimensional result therefore applies to $\varphi_z(t)=f(z+te)$. Since $|z+te|^2=|z|^2+t^2$, the function $f(s)-c|s|^2/2$ is convex on these slices.

Now take any closed segment in $D$ parallel to $e$, with endpoints $z+t_1e$ and $z+t_2e$. Choose $z_j\to z$ satisfying the preceding conditions. Since the segment is compact and $D$ is open, the entire segment $[z_j+t_1e,z_j+t_2e]$ lies in $D$ for all sufficiently large $j$. Applying the convexity inequality on these segments and passing to the limit by continuity of $f$ gives the same inequality on the original segment. Since $e$ was arbitrary, the function is convex on $D$.
\end{proof}

\begin{lemma}[A quadratic upper bound at every supporting normal]\label{lem:support-quadratic}
Let $v\in S^{d-1}$ be arbitrary and write $F_K(v)=\{p\}$. For all sufficiently small $\xi\in v^\perp$,
\begin{equation}\label{eq:globalize-quadratic}
 h_K(v+\xi)-\ip{p}{v+\xi}\le \delta|\xi|^2/2.
\end{equation}
\end{lemma}
\begin{proof}
Use the graph from Lemma~\ref{lem:active-normal} with base point $p$ and vertical direction $v$. By Lemmas~\ref{lem:graph-hessian} and~\ref{lem:strong-graph}, the function $g(s)=f(s)-|s|^2/(2\delta)$ is convex. For $s\in D$ and $0<t<1$, we use $g(0)=0$ and $f(ts)\ge0$ to obtain
\[
 t g(s)\ge g(ts)=f(ts)-t^2|s|^2/(2\delta)\ge-t^2|s|^2/(2\delta).
\]
Dividing by $t$ and letting $t\downarrow0$ gives $f(s)\ge|s|^2/(2\delta)$.

Let $U$ be the open cylindrical neighborhood of $p$ in Lemma~\ref{lem:active-normal}. If $K\setminus U$ is nonempty, it is a closed subset of the compact set $K$ and excludes $p$. Strict convexity gives $F_K(v)=\{p\}$, so the continuous function $h_K(v)-\ip{x}{v}$ is everywhere positive on $K\setminus U$ and attains a strictly positive minimum there:
\[
 \gamma=\min_{x\in K\setminus U}\bigl(h_K(v)-\ip{x}{v}\bigr)
 =\ip{p}{v}-\max_{x\in K\setminus U}\ip{x}{v}.
\]
When $|\xi|\operatorname{diam}K<\gamma$, the Cauchy--Schwarz inequality gives, for every $x\in K\setminus U$,
\[
 \ip{x-p}{v+\xi}\le-\gamma+|\xi|\operatorname{diam}K<0.
\]
Since $p\in K$, the support value at $v+\xi$ is at least $\ip{p}{v+\xi}$. Thus all support points lie in $U$. This holds immediately if $K\setminus U$ is empty. Applying the same argument to arbitrarily small open balls centered at $p$ also shows that the support points tend to $p$ as $\xi\to0$.

Any support point in $U$ has the form $p+s-f(s)v$ with $s\in D$, so its contribution to the support value relative to $p$ is $\ip{s}{\xi}-f(s)$. For sufficiently small $\xi$, the point $s=\delta\xi$ lies in $D$ and maximizes $\ip{s}{\xi}-|s|^2/(2\delta)$ by completing the square. Using the lower bound on $f$ for $s\in D$ gives
\[
 h_K(v+\xi)-\ip{p}{v+\xi}
 \le \sup_{s\in D}\bigl(\ip{s}{\xi}-|s|^2/(2\delta)\bigr)
 =\delta|\xi|^2/2.
\]
\end{proof}

\begin{lemma}[Local affine minorants and global supporting balls of fixed radius]\label{lem:globalize-support}
Suppose $d\ge2$. If a continuous function $H:\mathbb R^d\to\mathbb R$ admits a local supporting affine minorant at every point of $\mathbb R^d\setminus\{0\}$, then $H$ is convex on $\mathbb R^d$. Applied to $H_R(z)=R|z|-h_K(z)$ for $R>\delta$, this gives, for each outer unit normal $v$ and its contact point $p$,
\begin{equation}\label{eq:fixed-ball}
 K\subset B(p-\delta v,\delta).
\end{equation}
\end{lemma}
\begin{proof}
A local supporting affine minorant is an affine function that agrees with $H$ at the point and is at most $H$ on some neighborhood of that point. First restrict $H$ to a line that avoids the origin. Suppose that on a closed interval $[a,b]$, the function exceeds its endpoint chord $L$ at some point. Then $H-L$ has a strictly positive maximum $M$ on that interval. All maximizers lie in $(a,b)$. At any maximizer, subtracting $L$ from a local supporting affine minorant gives such a minorant for $H-L$. Its slope must be zero, since a nonzero slope would give values greater than $M$ on one side. Thus $H-L$ is at least $M$ and at most $M$ in a neighborhood of each maximizer. The set of maximizers is therefore both open and closed in $(a,b)$. By connectedness, $H-L$ equals $M$ throughout $(a,b)$, contradicting continuity and the zero endpoint values of $H-L$. Hence the restriction of $H$ to each such line is convex.

For a line through the origin, translate it by nonzero transverse vectors tending to zero to obtain parallel lines that avoid the origin. Apply the convexity inequality on the translated copies of any segment on the original line, and let the translation tend to zero. Continuity of $H$ gives the same inequality on the original segment. Thus $H$ is convex on all of $\mathbb R^d$.

Now set $H=H_R$ and fix a unit direction $v$ and its contact point $p$. From \eqref{eq:globalize-quadratic} and
\[
 R\bigl(\sqrt{1+|\xi|^2}-1\bigr)
 =\frac{R|\xi|^2}{\sqrt{1+|\xi|^2}+1}\ge\frac{\delta|\xi|^2}{2}
\]
for all sufficiently small $\xi\in v^\perp$, we obtain $H_R(v+\xi)\ge\ip{Rv-p}{v+\xi}$, with equality at $\xi=0$. For $z$ near $v$, write $z=\lambda(v+\xi)$ with $\lambda=\ip{z}{v}>0$ and $\xi=z/\lambda-v\in v^\perp$. As $z\to v$ we have $\xi\to0$, so positive homogeneity extends the supporting inequality to an open neighborhood of $v$. Again by positive homogeneity, such a local supporting minorant exists at every nonzero point. The first part of the proof then gives global convexity of $H_R$.

A local supporting affine minorant of a convex function is also a global minorant. Indeed, if the function were below the affine function at some point, convexity on the segment from that point to the point of contact would give the same strict inequality arbitrarily close to the latter. We conclude that for every $z$,
\[
 h_K(z)\le\ip{p-Rv}{z}+R|z|=h_{B(p-Rv,R)}(z).
\]
By the support function criterion for inclusion, $K\subset B(p-Rv,R)$. Letting $R\downarrow\delta$ gives $|y-p+\delta v|\le\delta$ for each $y\in K$ by continuity, which is \eqref{eq:fixed-ball}.
\end{proof}

\begin{lemma}[Minimum-width chords and constant width]\label{lem:direct-width}
For every $p\in\partial K$, one has $K\subset B(p,\delta)$. In particular, $w_K(u)=\delta$ for every $u\in S^{d-1}$.
\end{lemma}
\begin{proof}
Choose $u\in A_p$ and independently choose $q\in F_K(-u)$. Since $p\in F_K(u)$, equation~\eqref{eq:sum} gives $p-q\in F_{K-K}(u)=\{\delta u\}$. Thus $q=p-\delta u$ and the outer normal considered at $q$ is $-u$. Applying \eqref{eq:fixed-ball} to the pair $(q,-u)$ yields a ball containing $K$ with radius $\delta$ and center $q+\delta u=p$.

The diameter is attained by a pair of boundary points, since an interior endpoint could be moved slightly away from the other endpoint to increase the distance. Since $K\subset B(p,\delta)$ for every boundary point $p$, it follows that $\operatorname{diam}K\le\delta$. The width in every direction is at least $\delta$ and at most the diameter, so $K$ has constant width.
\end{proof}

\end{document}